\documentclass[11pt]{article}
\usepackage[T1]{fontenc}
\usepackage{lmodern,amsmath,amssymb,amsthm,mathtools}
\usepackage[letterpaper,left=1.12in,right=1.12in,top=1.00in,bottom=1.05in]{geometry}
\usepackage{microtype,enumitem}
\usepackage[colorlinks=true,linkcolor=blue,filecolor=blue,urlcolor=blue,citecolor=cyan]{hyperref}
\usepackage{cite}
\usepackage{xcolor}

\hypersetup{pdftitle={Hitting times for the Erdos--Ko--Rado theorem},pdfauthor={}}

\newtheorem{theorem}{Theorem}[section]
\newtheorem{lemma}{Lemma}[section]
\newtheorem{proposition}{Proposition}[section]
\newtheorem{corollary}{Corollary}[section]
\newtheorem{conjecture}{Conjecture}[section]
\newtheorem{claim}{Claim}[section]
\newtheorem{question}{Question}[section]
\theoremstyle{remark}

\numberwithin{equation}{section}
\newcommand{\Sx}{\mathcal S_x}
\newcommand{\A}{\mathcal A}
\newcommand{\B}{\mathcal B}
\newcommand{\F}{\mathcal F}
\newcommand{\T}{\mathcal T}
\newcommand{\Prob}{\mathbb P}
\newcommand{\Ex}{\mathbb E}
\newcommand{\EKR}{\mathrm{EKR}}
\setlist[enumerate]{label=(\roman*),leftmargin=*,itemsep=3pt}
\allowdisplaybreaks
\title{Hitting times for the Erd\H{o}s--Ko--Rado theorem}

\author{Jiabao Yang\footnote{Email: jbyang1215@nju.edu.cn}\\
\small{School of Mathematics, Nanjing University, Nanjing 210093, P.R. China}}
\date{}
\begin{document}
\maketitle
\begin{abstract}
Consider the process that adds the edges of the Kneser graph $K(n,k)$ in a uniformly random order, where $n\geq 2k+1$ and $k\ge2$. 
The vertices of $K(n,k)$ are the $k$-subsets of $[n]=\{1,\ldots,n\}$, and two sets are adjacent exactly when they are disjoint. 
A star is the family of all $k$-sets containing a fixed element. 
A near-star is obtained from a star by replacing one member with a $k$-set that does not contain the centre of the star.
Balogh, Krueger, and Luo proved that when $n=2k+1$, with high probability the independence number falls to $\binom{n-1}{k-1}$ as soon as every star is maximal, and the stars become the only maximum independent sets as soon as the last independent near-star disappears. In this paper, we prove both statements for $\xi n\le k\le(1/2-\xi)n$, where $0<\xi<1/4$ is fixed. Together with the boundary cases noted by Balogh, Krueger, and Luo, our result settles their conjecture for all $n>2k+1$.
Let $\tau_\ell$ be the first step at which, for every star with centre $x$, each $k$-set not containing $x$ has at least $\ell$ neighbours in that star. 
For $\xi n\le k\le(1/2-\xi)n$, we also prove that there is a constant $c_\xi>0$ such that, with high probability, 
for every integer $1\le\ell\le c_\xi n$, the largest independent family at step $\tau_\ell$ that is not contained in a star has size $\binom{n-1}{k-1}-\ell+1$.
This gives a partial answer to a question of Balogh, Krueger, and Luo.
\end{abstract}


\section{Introduction}\label{sec:introduction}

For a positive integer $n$, let $[n]=\{1,\ldots,n\}$, and let $\binom{[n]}k$ denote the family of all subsets of $[n]$ of size $k$. A family is \emph{$k$-uniform} if every member has size $k$, and it is \emph{intersecting} if any two distinct members have nonempty intersection. Throughout the paper, $n\ge2k+1$ and $k\ge2$. The \emph{Kneser graph} $K(n,k)$ has vertex set $\binom{[n]}k$, with two vertices adjacent exactly when the corresponding sets are disjoint. 

For a graph $H$, we denote its vertex set and edge set by $V(H)$ and $E(H)$. An \emph{independent set} in a graph contains no two adjacent vertices. It is \emph{maximal} if it is not properly contained in another independent set, and it is \emph{maximum} if its size is largest among all independent sets. The \emph{independence number} $\alpha(H)$ is the size of a maximum independent set in $H$. Thus the independent sets of $K(n,k)$ are precisely the $k$-uniform intersecting families on $[n]$.

For $x\in[n]$, the \emph{star} with centre $x$ is $\Sx=\{A\in\binom{[n]}k:x\in A\}$. We write $A\notin\Sx$ for a vertex $A\in\binom{[n]}k$ with $x\notin A$. Thus $\Sx$ has $\binom{n-1}{k-1}$ members, and its complement $\binom{[n]\setminus\{x\}}{k}$ has $\binom{n-1}{k}$ members. In $K(n,k)$, each $A\notin\Sx$ has exactly $\binom{n-k-1}{k-1}$ neighbours in $\Sx$, since such a neighbour consists of $x$ and $k-1$ elements of $[n]\setminus(A\cup\{x\})$.

The classical theorem of Erd\H{o}s, Ko, and Rado \cite{EKR} determines the maximum size of an intersecting family.

\begin{theorem}[Erd\H{o}s--Ko--Rado \cite{EKR}]\label{thm:classical-ekr}
Let $n\ge2k+1$ and $k\ge2$. If $\F\subseteq\binom{[n]}k$ is intersecting, then $|\F|\le \binom{n-1}{k-1}$.
\end{theorem}

For intersecting families with no common element, Hilton and Milner \cite{HM} proved the following sharp bound.

\begin{theorem}[Hilton--Milner \cite{HM}]\label{thm:classica-hm}
Let $n\ge2k+1$ and $k\ge2$. If $\F\subseteq\binom{[n]}k$ is intersecting and is not contained in a star, then $|\F|\le \binom{n-1}{k-1}-\binom{n-k-1}{k-1}+1$. This bound is attained. In particular, the maximum independent sets of $K(n,k)$ are exactly its stars.
\end{theorem}

We next recall some results on the typical structure of intersecting families. Balogh, Das, Delcourt, Liu, and Sharifzadeh~\cite{BDDLS} determined the logarithmic asymptotics of the number of independent sets in $K(n,k)$. 
Balogh, Das, Liu, Sharifzadeh, and Tran~\cite{BDLST} and, independently, 
Frankl and Kupavskii~\cite{FK} proved that, as $k \to \infty$, almost all such independent sets are contained in stars when $n\ge2k+2+C\sqrt{k\log k}$, 
where $C$ is a sufficiently large absolute constant in~\cite{BDLST} and $C=2$ in~\cite{FK}. 
Later, Balogh, Garcia, Li, and Wagner~\cite{BGLW} extended this conclusion to $n\ge2k+100\log k$ and conjectured that it holds for every $n\ge2k+2$. 
Yang~\cite{Yang2026} established the result for $n\ge2k+3$, and Li~\cite{Li2026} resolved the remaining case $n=2k+2$. 
When $n=2k+1$ and $k \to \infty$, almost all intersecting families have no common element \cite{Li2026}.

In this paper, we study a random version of the Erd\H{o}s--Ko--Rado theorem. Deleting edges of $K(n,k)$ leaves every star independent, but may create an independent set larger than a star.

For $p=p(n,k)\in[0,1]$, form $K_p(n,k)$ by including each edge of $K(n,k)$ independently with probability $p$ and keeping all vertices.
We allow $k=k(n)$ to depend on $n$. An event holds \emph{with high probability} if its probability tends to one as $n\to\infty$ along every sequence in the stated range.

This leads to the following question of Bollob\'as, Narayanan, and Raigorodskii \cite{BNR}.

\begin{question}[Bollob\'as, Narayanan, and Raigorodskii \cite{BNR}]\label{ques:BNR}
For which values of $p$ does $\alpha(K_p(n,k))=\binom{n-1}{k-1}$ hold with high probability?
\end{question}

We also consider the stronger property that every maximum independent set is a star. A \emph{spanning subgraph} of a graph has the same vertex set and a subset of its edges. 
A spanning subgraph of $K(n,k)$ is \emph{EKR} if every maximum independent set is a star. 
Stars remain independent in every spanning subgraph, so the EKR property implies that the independence number is $\binom{n-1}{k-1}$. 
However, an independent family in such a subgraph need not be intersecting, since some edges between disjoint sets may have been deleted.
A property is \emph{increasing} if adding edges preserves it. 
Both $\alpha(K_p(n,k))=\binom{n-1}{k-1}$ and the EKR property are increasing, because adding edges can only remove independent sets and every star remains independent.

For such a property, $p_0=p_0(n,k)$ is a \emph{sharp threshold} if, for every fixed $\varepsilon\in(0,1)$, the probability of the property tends to zero for $p\le(1-\varepsilon)p_0$ and tends to one for $p\ge(1+\varepsilon)p_0$, whenever the respective inequalities allow $p\in[0,1]$. 
All logarithms in this paper are natural. 

Throughout the paper, let $\lambda=\log\bigl(n\binom{n-1}{k}\bigr)$ and let $p_0=p_0(n,k)$ be given by
\begin{equation}\label{eq:critical}
p_0=p_0(n,k)=\begin{cases}
3/4,&n=2k+1,\\[2pt]
\dfrac{\lambda}{\binom{n-k-1}{k-1}},&n>2k+1.
\end{cases}
\end{equation}

Bollob\'as, Narayanan, and Raigorodskii \cite{BNR} proved that $p_0$ is a sharp threshold when $k=o(n^{1/3})$. 
Later, Balogh, Bollob\'as, and Narayanan \cite{BBN} obtained sufficient conditions for every $k\le(1/2-\delta)n$, where $\delta>0$ is fixed. 
Their bounds allow $p$ to be a negative power of $\binom{n-1}{k-1}$. 
Using a removal lemma for families with few disjoint pairs, Das and Tran~\cite{DT} proved that, for some absolute constant $C$, $p_0$ is a sharp threshold when $k\to\infty$ and $k\le n/C$. In this range the relative error $\varepsilon$ may tend to zero provided that $k\varepsilon\to\infty$. 
They also determined the threshold within a constant factor when $k/n$ is bounded away from $1/2$. Devlin and Kahn \cite{DK} obtained a constant factor bound throughout the remaining range. In particular, they showed that $\alpha(K_p(2k+1,k))=\binom{2k}{k-1}$ with high probability for some fixed $p<1$.

Balogh, Krueger, and Luo \cite{BKL} subsequently proved that $p_0$ is a sharp threshold for all $n\ge2k+1$. More precisely, they proved the following theorem.

\begin{theorem}[{Balogh, Krueger, and Luo \cite{BKL}}]\label{thm:threshold}
Let $n\ge2k+1$, $k\ge2$, and let $\varepsilon\in(0,1)$ be fixed. If $0\le p\le(1-\varepsilon)p_0$, then $\alpha(K_p(n,k))>\binom{n-1}{k-1}$ with high probability. If $(1+\varepsilon)p_0\le p\le1$, then $K_p(n,k)$ is EKR with high probability.
\end{theorem}

Theorem \ref{thm:threshold} determines the sharp threshold. A more precise question concerns the corresponding random process. If the edges of $K(n,k)$ are added one at a time in random order, at which step does the independence number first become $\binom{n-1}{k-1}$?
A necessary condition is that every star is a maximal independent set, since otherwise a star can be enlarged by adding another vertex. It is therefore natural to ask whether, with high probability, the independence number becomes $\binom{n-1}{k-1}$ as soon as every star is maximal. Das and Tran \cite{DT} suggested this hitting time question, and Balogh, Krueger, and Luo \cite{BKL} proved it when $n=2k+1$. 
They also established an analogous hitting time theorem for the EKR property. 

To state these results precisely, we first introduce two types of families.
A \emph{superstar} is a family $\Sx\cup\{A\}$ with $A\notin\Sx$, and a \emph{near-star} is a family $(\Sx\setminus\{B\})\cup\{A\}$ with $A\notin\Sx$ and $B\in\Sx$. Their sizes are $\binom{n-1}{k-1}+1$ and $\binom{n-1}{k-1}$, respectively. The star $\Sx$ is maximal precisely when no $A\notin\Sx$ can be added to it while preserving independence. A near-star differs from $\Sx$ in one member on each side, whereas two distinct stars differ in $\binom{n-2}{k-1}\ge3$ members on each side. Thus a near-star cannot itself be a star.

For a family $\F\subseteq\binom{[n]}k$, define its \emph{distance} to the nearest star by
\[
\operatorname{dist}_{\star}(\F)=\min_{y\in[n]}|\F\setminus\mathcal S_y|.
\]
Choose $x=x(\F)$ to be the smallest element of $[n]$ attaining this minimum, and let $\A=\F\setminus\Sx$ and $\B=\Sx\setminus\F$. Then $|\A|=\operatorname{dist}_{\star}(\F)$ and $\F=(\Sx\setminus\B)\cup\A$. If $|\F|=|\Sx|$, then we also have $|\B|=|\A|$. In this case, $\operatorname{dist}_{\star}(\F)$ is the minimum number of members of $\F$ that must be replaced to obtain a star. It equals $0$ precisely for stars and $1$ precisely for near-stars. The rule for choosing $x$ makes the associated triple $(x,\A,\B)$ unique.

Let $m=|E(K(n,k))|$. Order these $m$ edges uniformly at random, and let $G_i$ be the spanning subgraph containing the first $i$ edges, for $0\le i\le m$. The sequence $(G_i)_{i=0}^m$ is the \emph{random subgraph process}. For an increasing property that holds in $K(n,k)$, its \emph{hitting time} is the least index $i$ for which $G_i$ has that property. We consider
\[
\begin{aligned}
\tau_{\mathrm{super}}&=\min\{i:G_i\text{ has no independent superstar}\},\\
\tau_\alpha&=\min\left\{i:\alpha(G_i)=\binom{n-1}{k-1}\right\},\\
\tau_{\mathrm{near}}&=\min\{i:G_i\text{ has no independent near-star}\},\\
\tau_{\EKR}&=\min\{i:G_i\text{ is EKR}\}.
\end{aligned}
\]
Since a superstar has size $\binom{n-1}{k-1}+1$ and a near-star has size $\binom{n-1}{k-1}$ but is not a star, every ordering of the edges satisfies
\begin{equation}\label{eq:time-order}
\tau_\alpha\ge\tau_{\mathrm{super}}\quad \text{and} \quad \tau_{\EKR}\ge\tau_{\mathrm{near}}.
\end{equation}

Balogh, Krueger, and Luo \cite{BKL} proved that both inequalities become equalities with high probability when $n=2k+1$.

\begin{theorem}[{Balogh, Krueger, and Luo \cite{BKL}}]\label{thm:knownhitting}
For $n=2k+1$ and $k\to\infty$, with high probability,
\[
\tau_\alpha=\tau_{\mathrm{super}}\quad \text{and} \quad \tau_{\EKR}=\tau_{\mathrm{near}}.
\]
\end{theorem}

They further proposed the following extension of Theorem \ref{thm:knownhitting}.

\begin{conjecture}[{Balogh, Krueger, and Luo \cite{BKL}}]\label{conj:BKL}
Suppose that $n>2k+1$ and $k\ge2$. Then, with high probability,
\[
\tau_\alpha=\tau_{\mathrm{super}}\quad \text{and} \quad \tau_{\EKR}=\tau_{\mathrm{near}}.
\]
\end{conjecture}

In the discussion after Conjecture~1.5 and in the closing remark of Section~4.5 of \cite{BKL}, Balogh, Krueger, and Luo explain how earlier arguments extend to the following two ranges.

\begin{proposition}[{Balogh, Krueger, and Luo \cite{BKL}}]\label{prop:boundary}
Suppose $n>2k+1$, $k\ge2$, and either $k=o(n)$ or $n-2k=o(n)$. Then, with high probability, $\tau_\alpha=\tau_{\mathrm{super}}$ and $\tau_{\EKR}=\tau_{\mathrm{near}}$.
\end{proposition}

In this paper, we prove Conjecture \ref{conj:BKL} in the remaining range, where both $k$ and $n-2k$ are bounded below by a fixed positive multiple of $n$. In particular, this range includes $n=4k$, which was singled out in \cite{BKL} as an unresolved case.

\begin{theorem}\label{thm:central}
Fix $0<\xi<1/4$ and suppose that $\xi n\le k\le(1/2-\xi)n$. With high probability, $\tau_\alpha=\tau_{\mathrm{super}}$ and $\tau_{\EKR}=\tau_{\mathrm{near}}$.
\end{theorem}

Together with Proposition \ref{prop:boundary}, Theorem \ref{thm:central} yields the following corollary, which proves Conjecture \ref{conj:BKL}.

\begin{corollary}\label{cor:all}
For every sequence of integer pairs $(n,k)$ satisfying $n\to\infty$ and $2\le k<(n-1)/2$, the equalities $\tau_\alpha=\tau_{\mathrm{super}}$ and $\tau_{\EKR}=\tau_{\mathrm{near}}$ both hold with high probability.
\end{corollary}

Balogh, Krueger, and Luo \cite{BKL} also asked a more general question about independent families not contained in a star. 
For a spanning subgraph $H$ of $K(n,k)$, a vertex $A\in\binom{[n]}k$, and a family $\mathcal U\subseteq\binom{[n]}k$, write $d_H(A,\mathcal U)$ for the number of neighbours of $A$ in $\mathcal U$ in the graph $H$. For each integer $1\le\ell\le\binom{n-k-1}{k-1}$, define
\[
\tau_\ell=\min\left\{i:\text{for every }x\in[n]\text{ and }A\notin\Sx,\ d_{G_i}(A,\Sx)\ge\ell\right\}.
\]
An independent superstar based at $x$ exists exactly when some $A\notin\Sx$ has no neighbour in $\Sx$. An independent near-star based at $x$ exists exactly when some $A\notin\Sx$ has at most one such neighbour, since deleting a single member of $\Sx$ must remove all of them. Thus $\tau_1=\tau_{\mathrm{super}}$ and $\tau_2=\tau_{\mathrm{near}}$.

\begin{question}[{Balogh, Krueger, and Luo \cite{BKL}}]\label{ques:nonstar}
For $1\le\ell\le\binom{n-k-1}{k-1}$, does the largest independent set of $G_{\tau_\ell}$ not contained in a star have size $\binom{n-1}{k-1}-\ell+1$ with high probability?
\end{question}

When $\ell=\binom{n-k-1}{k-1}$, every edge has appeared. Indeed, if an edge $AB$ is missing, then for any $x\in B$ the vertex $A$ is missing a neighbour in $\Sx$. Theorem~\ref{thm:classica-hm} therefore answers the question at this level.
For the range in which $k$ and $n-2k$ are both proportional to $n$, we obtain the following partial answer.

\begin{theorem}\label{thm:linear-levels}
For every fixed $0<\xi<1/4$, there is a constant $c_\xi>0$ with the following property. If $\xi n\le k\le(1/2-\xi)n$, then, with high probability, for every integer $1\le\ell\le c_\xi n$ the largest independent family in $G_{\tau_\ell}$ not contained in a star has size
\[
\binom{n-1}{k-1}-\ell+1.
\]
\end{theorem}

In particular, throughout the range $\xi n\le k\le(1/2-\xi)n$, Theorem~\ref{thm:linear-levels} answers Question \ref{ques:nonstar} for every fixed $\ell$ and for every sequence $\ell=o(n)$.

\medskip\noindent\textbf{Proof outline.}
Our proof proceeds in two main steps. 
We first show that, slightly below $p_0$, every family of size $\binom{n-1}{k-1}$ that induces $O(n^2)$ edges is close to a star. 
To prove this, we bound the number of vertices with few neighbours in stars in the random graph and use the counting lemmas of Balogh, Krueger, and Luo. 
To apply this estimate to an independent family with $O(n)$ fewer members than a star, we enlarge the family to the size of a star by adding $O(n)$ members. A bound on the maximum degree shows that these members add only $O(n^2)$ edges, so the preceding estimate applies.
We then use a count of spanning trees to show that, throughout an interval containing the relevant hitting times, every nonempty small family $\A$ outside a star has at least $|\A|+\ell-1$ neighbours in the star whenever each member has at least $\ell$ neighbours there. By accounting for the number of labellings of each tree, we allow $\ell$ to grow linearly with $n$. Combining these estimates proves the two hitting time equalities and Theorem \ref{thm:linear-levels}.

The paper is organized as follows. Section \ref{sec:prelim} contains the notation and results used in the proof. Section \ref{sec:process} establishes the required estimates for the random subgraph process. Section \ref{sec:proof} completes the proofs of Theorems \ref{thm:central} and \ref{thm:linear-levels} and of Corollary \ref{cor:all}.

\section{Preliminaries}\label{sec:prelim}

\subsection{Notation}
For a graph $H$ and a vertex $v\in V(H)$, let $N_H(v)$ be the set of neighbours of $v$. 
For $V\subseteq V(H)$, define $N_H(V)=\bigcup_{v\in V}N_H(v)$. 
For $v\in V(H)$ and $U\subseteq V(H)$, let $d_H(v,U)=|N_H(v)\cap U|$.  
For disjoint subsets $V,U\subseteq V(H)$, let $H[V,U]$ denote the bipartite graph with parts $V,U$ and all edges of $H$ between them, and let $e_H(V,U)$ be its number of edges. We use $e_H(V)$ for the number of edges with both endpoints in $V$, and $\Delta(H)$ for the maximum degree of $H$.

For a positive function $g$, we use $f=o(g)$ to mean $f/g\to0$ and $f=O(g)$ to mean $|f|\le Cg$ for a fixed $C$ and all sufficiently large $n$. We write $f=\omega(g)$ if $f/g\to\infty$. The notation $f=\Theta(g)$ means $c g\le f\le Cg$ for fixed positive constants $c,C$ and all sufficiently large $n$.

We denote probability and expectation by $\Prob$ and $\Ex$, respectively.
The notation $\operatorname{Bin}(r,p)$ denotes the distribution of the number of successes in $r$ independent trials, each with success probability $p$. 

For $x\in[n]$ and an integer $\sigma\ge1$, let $\T_x(\sigma)$ be the collection of all families $\F$ of size $\binom{n-1}{k-1}$ 
with centre $x(\F)=x$, distance $\operatorname{dist}_{\star}(\F)=\sigma$ and
\begin{equation}\label{eq:sparse}
e_{K(n,k)}(\F)\le\frac{5\sigma}{p_0}\log\frac{\binom{n-1}{k}}{\sigma}.
\end{equation}
Here $e_{K(n,k)}(\F)$ counts the unordered pairs of disjoint members of $\F$, that is, the edges induced by $\F$ in $K(n,k)$.
Since both the choice of $x(\F)$ and condition \eqref{eq:sparse} depend only on $\F$ and $K(n,k)$, $\T_x(\sigma)$ is determined before the random edges are chosen.

\subsection{Tools}
We use the following forms of the Chernoff bounds~\cite[Theorem 2.1]{JLR}.

\begin{lemma}[Chernoff \cite{JLR}]\label{lem:chernoff}
Let $X$ have distribution $\operatorname{Bin}(r,p)$ with mean $\mu=rp>0$. For $0<t<\mu$,
\[
\Prob(X\le t)\le\exp\bigl(-\mu+t+t\log(\mu/t)\bigr).
\]
For $t\ge\mu$, we have $\Prob(X\ge t)\le(e\mu/t)^t$. Also, $\Prob(X\le\mu/2)\le e^{-\mu/8}$.
\end{lemma}

Fix $0<\xi<1/4$. For the estimates in this section and Section~\ref{sec:process}, and for the proofs of Theorems~\ref{thm:central} and~\ref{thm:linear-levels}, we work in the range
\begin{equation}\label{eq:range}
\xi n\le k\le(1/2-\xi)n.
\end{equation}
In these estimates, $\xi$ is fixed as $n\to\infty$.

By definition, $e^\lambda=n\binom{n-1}{k}$ is the number of pairs $(x,A)$ with $x\in[n]$ and $A\in\binom{[n]\setminus\{x\}}{k}$. By \eqref{eq:range}, we have $n-2k\ge2\xi n>1$ for sufficiently large $n$. Hence $n>2k+1$, and \eqref{eq:critical} gives $p_0=\lambda/\binom{n-k-1}{k-1}$.
In $K(n,k)$, every vertex outside $\Sx$ has exactly $\binom{n-k-1}{k-1}$ neighbours in $\Sx$, while every vertex in $\Sx$ has exactly
\[
D=\binom{n-k}{k}=\frac{n-k}{k}\binom{n-k-1}{k-1}
\]
neighbours outside $\Sx$.
Since $n>2k$ and $k\ge\xi n$, the maximum degree of $K(n,k)[\binom{[n]}k\setminus\Sx,\Sx]$ is $D$, and $\binom{n-k-1}{k-1}\le D\le \frac{\binom{n-k-1}{k-1}}{\xi}$.

\begin{lemma}\label{lem:binomial-estimates}
Under \eqref{eq:range}, as $n\to\infty$,
\[
\log\binom{n-1}{k}=\Theta(n),\quad
\log\binom{n-k-1}{k-1}=\Theta(n)
\quad\text{and}\quad
\lambda=\Theta(n).
\]
With $\beta=\xi\log(1+4\xi)/(2\log2)\in(0,1)$, we have
\begin{equation*}\label{eq:exponential}
\binom{n-k-1}{k-1}\ge\binom{n-1}{k}^{\beta}
\quad\text{and}\quad
\frac{\lambda^2}{\binom{n-k-1}{k-1}}=o(1).
\end{equation*}
\end{lemma}

\begin{proof}
For integers $u\ge v\ge1$, we have
\[
\binom uv=\prod_{j=0}^{v-1}\frac{u-j}{v-j}\ge\left(\frac uv\right)^v,
\]
since each factor is at least $u/v$. On the other hand, the binomial theorem implies $\binom uv\le2^u$.

For sufficiently large $n$, $\xi n\le k\le(1/2-\xi)n$ implies $n-1\ge2k$ and $k-1\ge\xi n/2$. Furthermore,
\[
\frac{n-k-1}{k-1}
=1+\frac{n-2k}{k-1}
\ge1+\frac{2\xi n}{n/2}
=1+4\xi.
\]
Consequently,
\[
\begin{aligned}
2^{\xi n}
&\le\binom{n-1}{k}\le2^n,\\
(1+4\xi)^{\xi n/2}
&\le\binom{n-k-1}{k-1}\le2^n.
\end{aligned}
\]
The first two estimates now follow by taking logarithms, and the third follows from $\lambda=\log n+\log\binom{n-1}{k}$.

Since $\beta=\xi\log(1+4\xi)/(2\log2)$ and $0<\xi<1/4$, we have $0<\beta<\xi/2<1$. The preceding bounds imply
\[
\binom{n-1}{k}^{\beta}
\le2^{\beta n}
=(1+4\xi)^{\xi n/2}
\le\binom{n-k-1}{k-1}.
\]
Finally, $\lambda=O(n)$ and $\binom{n-k-1}{k-1}\ge2^{\beta n}$ imply $\lambda^2/\binom{n-k-1}{k-1}=O(n^2 2^{-\beta n})=o(1)$.
\end{proof} 

We use this value of $\beta$ throughout the proofs under \eqref{eq:range}.

We next recall a consequence of the removal lemma of Das and Tran \cite{DT}, in the form derived by Balogh, Krueger, and Luo in \cite[Theorem 2.6]{BKL}.
\begin{theorem}\label{thm:edges}
There is an absolute constant $c>0$ such that, for every $n\ge2k+1$, $k\ge2$, and every family $\F\subseteq\binom{[n]}k$ of size $\binom{n-1}{k-1}$,
\[
e_{K(n,k)}(\F)\ge c\frac{n-2k}{n}\,\binom{n-k-1}{k-1}\operatorname{dist}_{\star}(\F).
\]
\end{theorem}

Choose a fixed $0<\gamma\le\min\{1,2c\xi\}$, where $c$ is given by Theorem \ref{thm:edges}.  We use the same $\gamma$ in the proof of Theorem~\ref{thm:close}.
By $\xi n\le k\le(1/2-\xi)n$, we have $(n-2k)/n\ge2\xi$. 
Thus, for every family $\F$ of size $\binom{n-1}{k-1}$ with $\operatorname{dist}_{\star}(\F)=\sigma$, Theorem \ref{thm:edges} implies
\[
e_{K(n,k)}(\F)\ge c\frac{n-2k}{n}\,\sigma\binom{n-k-1}{k-1}
\ge\gamma \sigma\binom{n-k-1}{k-1}.
\]

We also need the following forms of the counting lemmas in \cite{BKL}. In both statements, we count distinct subfamilies, since the same subfamily may arise from several choices of $\F$.

\begin{lemma}[{Balogh, Krueger, and Luo \cite[Lemmas 3.1 and 3.2]{BKL}}]\label{lem:counts}
Assume $\xi n\le k\le(1/2-\xi)n$, and fix $x\in[n]$ and an integer $\sigma\ge1$. Let $\F$ range over $\T_x(\sigma)$, with associated families $\A=\F\setminus\Sx$ and $\B=\Sx\setminus\F$. 
Then the following hold.
\begin{enumerate}
\item[(i)] The number of distinct subfamilies
\[
\left\{A\in\A:d_{K(n,k)}(A,\B)\ge\frac{\binom{n-k-1}{k-1}}{\sqrt n}\right\}
\]
is at most $\exp(o(\sigma\lambda))$.

\item[(ii)] For every fixed $\zeta\in(0,1/2]$, the number of distinct subfamilies
\[
\left\{B\in\B:d_{K(n,k)}(B,\A)\ge\zeta D\right\}
\]
is at most $\exp(o(\sigma\lambda))$.
\end{enumerate}
\end{lemma}

\begin{proof}
For completeness, we check that the parameter conditions in the cited lemmas hold in our range. In \cite[Lemma 3.1]{BKL}, the parameter $\delta=\delta(n,k)$ must satisfy $\delta\le1/2$ and
\[
\delta=\omega\left(\frac{n\log(n/(n-2k))}{k\log\binom{n-1}{k}}\right).
\]
By $\xi n\le k\le(1/2-\xi)n$ and Lemma \ref{lem:binomial-estimates}, we have $\log(n/(n-2k))=O(1)$, $k=\Theta(n)$ and $\log\binom{n-1}{k}=\Theta(n)$. Thus the fraction inside $\omega(\cdot)$ is $O(1/n)$, and $\delta=n^{-1/2}$ satisfies both conditions for sufficiently large $n$.

For \cite[Lemma 3.2]{BKL}, the corresponding conditions are $\delta\le1/2$ and
\[
\delta=\omega\left(\frac{k\log\log\binom{n-1}{k}}{n\log\binom{n-1}{k}}\right).
\]
Since $\log\log\binom{n-1}{k}=\log n+O(1)$, the fraction inside $\omega(\cdot)$ is $O((\log n)/n)$. Hence every fixed choice $\delta=\zeta\in(0,1/2]$ satisfies these conditions.

Finally, both lemmas bound the number of relevant subfamilies by $\exp\left(o\left(\sigma\log\left(\binom{n-1}{k}/\sigma\right)\right)\right)$. 
Since $\sigma\ge1$ and $\log\left(\binom{n-1}{k}/\sigma\right)\le\lambda$, these bounds can be written as $\exp(o(\sigma\lambda))$. 
\end{proof}

\section{The random subgraph process}\label{sec:process}
We realize the random subgraph process by assigning to each edge $e$ of $K(n,k)$ an independent random label $U_e$ uniformly distributed on $[0,1]$. 
Regard $U_e$ as the time at which $e$ appears. 
For $t\in[0,1]$, let $H_t$ be the spanning subgraph of $K(n,k)$ with edge set $\{e\in E(K(n,k)):U_e\le t\}$. 
For each fixed $t$, every edge $e$ belongs to $H_t$ with probability $\Prob(U_e\le t)=t$. 
Since the labels are independent, the events $\{e\in E(H_t)\}$ are independent over all edges $e$. 
Thus $H_t$ has the same distribution as $K_t(n,k)$. 
Moreover, if $s\le t$, then every edge with label at most $s$ also has label at most $t$, so $H_s\subseteq H_t$.

Recall that $m=|E(K(n,k))|$. 
For any two distinct edges $e$ and $f$, their labels are independent and have a continuous distribution, so $\Prob(U_e=U_f)=0$. 
Since there are only finitely many pairs of edges, with probability one we may order the edges as $e_1,\ldots,e_m$ so that $U_{e_1}<\cdots<U_{e_m}$. 
Moreover, the labels are independent and identically distributed, so permuting the edges does not change their joint distribution. 
Hence all $m!$ possible orders are equally likely, and each has probability $1/m!$. 
Adding the edges in this order therefore produces the process $(G_i)_{i=0}^m$ of Section~\ref{sec:introduction}. 
Now fix any $t\in[0,1]$ and let $j=|E(H_t)|$. 
Exactly $j$ labels are at most $t$, so the edges present in $H_t$ are precisely the first $j$ edges in this order. 
These are exactly the edges of $G_j$, and hence $H_t=G_{|E(H_t)|}$ for every $t\in[0,1]$.

We next introduce the corresponding continuous hitting times. For every integer $1\le\ell\le\binom{n-k-1}{k-1}$, let $q_\ell$ be the first time $t$ at which $d_{H_t}(A,\Sx)\ge\ell$ for every $x\in[n]$ and every $A\notin\Sx$. 
Each such $A$ has $\binom{n-k-1}{k-1}$ neighbours in $\Sx$ in $K(n,k)$, so $q_\ell$ exists. 
By construction, it is the label of the edge added at step $\tau_\ell$, and hence $H_{q_\ell}=G_{\tau_\ell}$. 
In particular, $H_{q_1}=G_{\tau_{\mathrm{super}}}$ and $H_{q_2}=G_{\tau_{\mathrm{near}}}$.

For the rest of this section and the proofs under \eqref{eq:range} in Section~\ref{sec:proof}, fix $0<\varepsilon<\min\{1/100,\beta/8\}$, where $\beta$ is given by Lemma~\ref{lem:binomial-estimates}, 
and define $p_-=(1-\varepsilon)p_0$ and $p_+=(1+\varepsilon)p_0$. 
By Lemma~\ref{lem:binomial-estimates}, $p_0=\lambda/\binom{n-k-1}{k-1}=o(1)$, so both $p_-$ and $p_+$ lie in $(0,1/2)$ for sufficiently large $n$. 
Choose a fixed $\kappa\in(0,1)$ sufficiently small that
\begin{equation}\label{eq:kappa}
\kappa\left(1+\log\frac{1+\varepsilon}{\kappa}\right)<\frac{\varepsilon}{2}
\quad\text{and}\quad
\frac{\kappa}{2}\log\frac{2e(1+\varepsilon)}{\xi\kappa}<\frac1{40}.
\end{equation}
Such a choice exists because $\kappa\log(C/\kappa)=\kappa\log C+\kappa\log(1/\kappa)\to0$ as $\kappa \to 0$ for every fixed $C>0$. 
Let $L=\lfloor\kappa\lambda\rfloor$. 
For sufficiently large $n$, we have $2\le L\le \kappa\lambda\le\binom{n-k-1}{k-1}$.

We also fix $0<\eta<1-\varepsilon$ such that $\varepsilon+\eta(1+\log((1-\varepsilon)/\eta))<\beta/4$. Such a choice exists because $\varepsilon<\beta/8$ and $\eta\log(1/\eta)\to0$ as $\eta\to0$. Let $Z$ count the pairs $(x,A)$ with $x\in[n]$, $A\notin\Sx$, and $d_{H_{p_-}}(A,\Sx)<\eta\lambda$.

\begin{lemma}\label{lem:window}
With high probability, $p_-<q_1\le q_2\le\cdots\le q_L\le p_+$ and $Z\le\binom{n-1}{k}^{\beta/2}$.
\end{lemma}
\begin{proof}
We first prove the lower bound on the hitting times. Fix a centre $x$. Each $A\notin\Sx$ has $\binom{n-k-1}{k-1}$ neighbours in $\Sx$ in $K(n,k)$, so the probability that it has none in $H_{p_-}$ is $(1-p_-)^{\binom{n-k-1}{k-1}}$. For distinct choices of $A$, these events are independent, since each edge from $A$ to $\Sx$ has a unique endpoint outside $\Sx$. Thus the number of vertices $A\notin\Sx$ with no neighbour in $\Sx$ in $H_{p_-}$ has distribution $\operatorname{Bin}\!\left(\binom{n-1}{k},(1-p_-)^{\binom{n-k-1}{k-1}}\right)$.
Since $\binom{n-k-1}{k-1}p_-^2=O\left(\frac{\lambda^2}{\binom{n-k-1}{k-1}}\right)=o(1)$, 
we have $\binom{n-k-1}{k-1}\log(1-p_-)=-(1-\varepsilon)\lambda+o(1)$. The expected number of these vertices therefore satisfies
\[
\binom{n-1}{k}(1-p_-)^{\binom{n-k-1}{k-1}}=\exp\bigl(\varepsilon\log \binom{n-1}{k}-(1-\varepsilon)\log n+o(1)\bigr)\longrightarrow\infty.
\]
Since a binomial variable with mean $\mu$ is zero with probability at most $e^{-\mu}$, with high probability some $A\notin\Sx$ has no neighbour in this fixed star at time $p_-$, and $q_1>p_-$ follows.

We next prove that $q_L\le p_+$ with high probability. If $q_L>p_+$, then there is a pair $(x,A)$ with $A\notin\Sx$ and $d_{H_{p_+}}(A,\Sx)<L$. Fix any $x\in[n]$ and $A\notin\Sx$. In $K(n,k)$, exactly $\binom{n-k-1}{k-1}$ edges join $A$ to $\Sx$, and each of these edges is present in $H_{p_+}$ independently with probability $p_+$. Thus $X=d_{H_{p_+}}(A,\Sx)$ has distribution $\operatorname{Bin}\left(\binom{n-k-1}{k-1},p_+\right)$ with mean $\mu=p_+\binom{n-k-1}{k-1}=(1+\varepsilon)\lambda$.

Since $L=\lfloor\kappa\lambda\rfloor$, the event $X<L$ implies $X\le\kappa\lambda$. Moreover, $0<\kappa\lambda<\mu$, so Lemma~\ref{lem:chernoff} with $t=\kappa\lambda$ yields
\[
\Prob(X<L)
\le \exp\left(-(1+\varepsilon)\lambda+\kappa\lambda\left(1+\log\frac{1+\varepsilon}{\kappa}\right)\right)
\le e^{-(1+\varepsilon/2)\lambda},
\]
where the last inequality follows from the first condition in \eqref{eq:kappa}.
For each of the $n$ choices of $x$, there are $\binom{n-1}{k}$ choices of $A$ outside $\Sx$. 
A union bound over these $n\binom{n-1}{k}=e^\lambda$ pairs gives $\Prob(q_L>p_+)\le e^\lambda e^{-(1+\varepsilon/2)\lambda}=e^{-\varepsilon\lambda/2}=o(1)$, 
since $\varepsilon>0$ is fixed and $\lambda\to\infty$. 
Thus $q_L\le p_+$ with high probability.

The remaining inequalities follow directly from the definitions: the degree condition for $q_{\ell+1}$ implies the one for $q_\ell$, so $q_1\le\cdots\le q_L$.

It remains to bound $Z$. For each fixed $x\in[n]$ and $A\notin\Sx$, the degree $d_{H_{p_-}}(A,\Sx)$ is binomial with mean $(1-\varepsilon)\lambda$. Since $\eta<1-\varepsilon$, Lemma~\ref{lem:chernoff} and the choice of $\eta$ give
\[
\Prob\bigl(d_{H_{p_-}}(A,\Sx)<\eta\lambda\bigr)
\le \exp\left(\left[-(1-\varepsilon)+\eta\left(1+\log\frac{1-\varepsilon}{\eta}\right)\right]\lambda\right)
\le e^{-(1-\beta/4)\lambda}.
\]
Summing over the $e^\lambda$ pairs $(x,A)$ gives $\Ex Z\le e^{\beta\lambda/4}$. By Markov's inequality,
\[
\Prob\left(Z>\binom{n-1}{k}^{\beta/2}\right)\le\frac{e^{\beta\lambda/4}}{\binom{n-1}{k}^{\beta/2}}=n^{\beta/4}\binom{n-1}{k}^{-\beta/4}=o(1),
\]
where we use $\log \binom{n-1}{k}=\Theta(n)$ by Lemma \ref{lem:binomial-estimates}. 
Combining these estimates proves the lemma.
\end{proof}

The next lemma provides the expansion estimate needed at the hitting times. It holds simultaneously for every time in $[p_-,p_+]$, and hence applies at the random times $q_1,\ldots,q_L$.

\begin{lemma}\label{lem:expansion}
With high probability, the following holds for every $t\in[p_-,p_+]$, every $x\in[n]$, every $\A\subseteq V(K(n,k))\setminus\Sx$ with $1\le|\A|\le\frac1{10}\binom{n-k-1}{k-1}$, and every integer $1\le\ell\le L$. If $d_{H_t}(A,\Sx)\ge\ell$ for every $A\in\A$, then
\[
|N_{H_t}(\A)\cap\Sx|\ge|\A|+\ell-1.
\]
When $\ell=1$, equality holds if and only if each member of $\A$ has exactly one neighbour in $\Sx$ in $H_t$ and these neighbours are distinct.
\end{lemma}

\begin{proof}
We first prove the following claim, which rules out a small connected bipartite graph containing all the neighbours of $\A$ in $\Sx$.
\begin{claim}\label{clm:no-connected}
With high probability, there are no $t\in[p_-,p_+]$, $x\in[n]$, $\A\subseteq V(K(n,k))\setminus\Sx$, and $\B\subseteq\Sx$ such that $2\le a:=|\A|\le\frac1{10}\binom{n-k-1}{k-1}$, $1\le b:=|\B|\le a+L-2$, the graph $H_t[\A,\B]$ is connected, and $N_{H_t}(\A)\cap\Sx\subseteq\B$.
\end{claim}
\begin{proof}
Suppose that such a pair $(\A,\B)$ exists at some $t\in[p_-,p_+]$.
Since $H_t[\A,\B]$ is connected, it contains a spanning tree with $a+b-1$ edges. 
Every edge of this tree belongs to $H_{p_+}$, since $H_t\subseteq H_{p_+}$.
On the other hand, since $N_{H_t}(\A)\cap\Sx\subseteq\B$, every edge of $K(n,k)$ from $\A$ to $\Sx\setminus\B$ is absent from $H_t$, and hence from $H_{p_-}$.

In $K(n,k)$, each $A\in\A$ has $\binom{n-k-1}{k-1}$ neighbours in $\Sx$, of which at most $b$ lie in $\B$. 
Thus at least $a\bigl(\binom{n-k-1}{k-1}-b\bigr)$ edges join $\A$ to $\Sx\setminus\B$, since each such edge is counted once at its endpoint in $\A$. 
These edges are distinct from the tree edges, whose endpoints in the star all lie in $\B$. 
For a fixed embedding of the tree, independence of the edge labels and the inequality $1-p_-\le e^{-p_-}$ therefore imply that the probability of both requirements is at most
\begin{equation}\label{eq:embedding-prob}
p_+^{a+b-1}\exp\left(-p_-a\left(\binom{n-k-1}{k-1}-b\right)\right).
\end{equation}

We now count the possible trees and their embeddings. Label the two parts of the tree by $[a]$ and $[b]$, respectively, and root the tree at vertex $1$ in the first part. 
Each of the other $a-1$ vertices in the first part has at most $b$ choices for its parent, 
and each of the $b$ vertices in the second part has at most $a$ choices. 
Since these choices determine all the tree edges, there are at most $b^{a-1}a^b$ labelled trees. 
For each tree, the root has $\binom{n-1}{k}$ possible images outside $\Sx$. 
Embed each child after its parent. 
By the degree bound in Section \ref{sec:prelim}, the image of the parent has at most $D=\binom{n-k}{k}$ neighbours on the opposite side in $K(n,k)$. 
Thus each of the $a+b-1$ remaining vertices has at most $D$ possible images, and the number of injective embeddings of each tree is at most $\binom{n-1}{k}D^{a+b-1}$.

To account for the different labellings of the same tree, fix $x,a,b$ and consider all injective embeddings of the labelled trees counted above with the first part outside $\Sx$ and the second part inside $\Sx$. For each embedding let $\A$ and $\B$ be the images of its two parts, respectively. Let $W$ count the embeddings 
for which all tree edges are present in $H_{p_+}$ and every edge from $\A$ to $\Sx\setminus\B$ is absent from $H_{p_-}$. 
Suppose that a pair $(\A,\B)$ as in the claim exists at some $t\in[p_-,p_+]$. 
Choose one spanning tree of $H_t[\A,\B]$. 
As observed above, this tree satisfies both requirements. 
There are $a!$ ways to assign the labels in $[a]$ to $\A$ and $b!$ ways to assign the labels in $[b]$ to $\B$. Each labelling corresponds to a distinct embedding counted by $W$. Therefore, $W\ge a!b!$ on this event, so Markov's inequality bounds its probability by $\mathbb E W/(a!b!)$.
By linearity of expectation, $\mathbb E W$ is the sum, over all labelled trees and their embeddings, of the probabilities that the two requirements hold. 
There are at most $a^b b^{a-1}$ such trees and at most $\binom{n-1}{k}D^{a+b-1}$ embeddings of each tree. 
Applying \eqref{eq:embedding-prob} to each embedding and taking a union bound over the $n$ choices of $x$,
we obtain, for fixed $a,b$, the following upper bound on the probability that such a pair exists for some centre:
\begin{equation}\label{eq:tree-bound}
n\binom{n-1}{k}\frac{a^b b^{a-1}}{a!\,b!}(Dp_+)^{a+b-1}
\exp\left(-p_-a\left(\binom{n-k-1}{k-1}-b\right)\right).
\end{equation}

We estimate the factors in \eqref{eq:tree-bound} separately. Let $C_1=(1+\varepsilon)/\xi$. Since $k\ge\xi n$, we have $Dp_+=(1+\varepsilon)\lambda(n-k)/k\le C_1\lambda$. Using $a!\ge(a/e)^a$ and $b!\ge(b/e)^b$, we obtain
\[
\frac{a^b b^{a-1}}{a!b!}(Dp_+)^{a+b-1}
\le \frac{(eC_1\lambda)^{a+b}}{bC_1\lambda}\left(\frac ab\right)^{b-a}
\le (eC_1\lambda)^{a+b}\left(\frac ab\right)^{b-a},
\]
where the last inequality holds for sufficiently large $n$ because $b\ge1$ and $\lambda\to\infty$.

First suppose that $b<a$. Then $(a/b)^{b-a}\le1$ and $a+b<2a$, so the last expression is at most $(eC_1\lambda)^{2a}$. 
If instead $b\ge a$, let $u=(b-a)/a$. 
Since $b\le a+L-2$, $a\ge2$, and $L=\lfloor\kappa\lambda\rfloor$, we have $0\le u\le\kappa\lambda/2$. 
Substituting $b=a(1+u)$, we deduce
\[
\log\left((eC_1\lambda)^{a+b}\left(\frac ab\right)^{b-a}\right)
=2a\log(eC_1\lambda)+au\log\frac{eC_1\lambda}{1+u}.
\]

To bound the second term, let $f(u)=u\log(eC_1\lambda/(1+u))$. 
Its derivative is $f'(u)=\log(C_1\lambda/(1+u))+1/(1+u)$. 
Since $C_1\lambda/(1+\kappa\lambda/2)\to 2C_1/\kappa>1$, this derivative is positive throughout $[0,\kappa\lambda/2]$ for sufficiently large $n$. 
Thus, evaluating at the right endpoint and using the second inequality in \eqref{eq:kappa}, we conclude that
\[
f(u)\le f(\kappa\lambda/2)
\le \frac{\kappa\lambda}{2}\log\frac{2eC_1}{\kappa}
<\frac{\lambda}{40}.
\]
Finally, $2\log(eC_1\lambda)<\lambda/40$ for sufficiently large $n$ by $\log\lambda=o(\lambda)$. 
It follows that the logarithm of the upper bound is at most $a\lambda/40$ when $b<a$ and at most $a\lambda/40+a\lambda/40=a\lambda/20$ when $b\ge a$. 
Hence, in both cases,
\[
\frac{a^b b^{a-1}}{a!\,b!}(Dp_+)^{a+b-1}\le e^{a\lambda/20}.
\]

To estimate the exponential factor in \eqref{eq:tree-bound}, observe that $L=o\left(\binom{n-k-1}{k-1}\right)$. Hence $L\le\frac1{100}\binom{n-k-1}{k-1}$ for sufficiently large $n$. Together with $a\le\frac1{10}\binom{n-k-1}{k-1}$, this gives $b\le a+L-2\le\frac{11}{100}\binom{n-k-1}{k-1}$. Hence, by the definition of $p_-$ and the bound $\varepsilon<1/100$,
\[
p_-a\left(\binom{n-k-1}{k-1}-b\right)
=(1-\varepsilon)a\lambda\left(1-\frac{b}{\binom{n-k-1}{k-1}}\right)
\ge\frac{99}{100}\cdot\frac{89}{100}a\lambda
>\frac{87}{100}a\lambda.
\]
Combining the two bounds and using $n\binom{n-1}{k}=e^\lambda$, we see that \eqref{eq:tree-bound} is at most
\[
e^\lambda e^{a\lambda/20}e^{-87a\lambda/100}\le e^\lambda e^{-4a\lambda/5}.
\]

For each $a\ge2$, there are at most $a+L$ possible values of $b$, since $1\le b\le a+L-2$. Summing the last bound over $b$ and then over $a$, we obtain
\[
e^\lambda\sum_{a=2}^{\infty}(a+L)e^{-4a\lambda/5}
=e^{-3\lambda/5}\sum_{j=0}^{\infty}(L+2+j)e^{-4j\lambda/5}
=O\bigl((L+1)e^{-3\lambda/5}\bigr)=o(1),
\]
where we used $j=a-2$, $e^{-4\lambda/5}\le1/2$ for sufficiently large $n$, and $L=O(\lambda)$. 
This proves the claim.
\end{proof}

We now deduce the lemma from Claim \ref{clm:no-connected}. With high probability, no pair described in the claim exists for any $t\in[p_-,p_+]$ and $x\in[n]$. 
On this event, fix $t,x,\A,\ell$ as in the lemma and let $J_1,\ldots,J_r$ be the connected components of $H_t[\A,N_{H_t}(\A)\cap\Sx]$. For each $i$, let $\A_i=V(J_i)\cap\A$ and $\B_i=V(J_i)\cap\Sx$. Every vertex in $\A$ has at least $\ell\ge1$ neighbours in the star in $H_t$, and every vertex on the other side is a neighbour of some member of $\A$. Thus each component meets both parts. Moreover, $N_{H_t}(\A_i)\cap\Sx=\B_i$, since every edge from $\A_i$ to a star neighbour places that neighbour in the same component.

If $|\A_i|\ge2$, then $|\A_i|\le|\A|\le\frac1{10}\binom{n-k-1}{k-1}$. 
Since $H_t[\A_i,\B_i]$ is connected and $\B_i$ contains all the neighbours of $\A_i$ in the star, 
it follows from Claim \ref{clm:no-connected} that $|\B_i|\ge|\A_i|+L-1$. 
Hence $|\B_i|\ge|\A_i|+L-1\ge|\A_i|+\ell-1$. 
If $|\A_i|=1$, the unique member of $\A_i$ has at least $\ell$ neighbours in $\B_i$, 
so again $|\B_i|-|\A_i|\ge\ell-1$. 
Since $\A$ is nonempty, $r\ge1$, and summing over the components yields
\[
|N_{H_t}(\A)\cap\Sx|-|\A|
=\sum_{i=1}^r\bigl(|\B_i|-|\A_i|\bigr)
\ge r(\ell-1)\ge\ell-1.
\]

When $\ell=1$, every summand is nonnegative, and any component with $|\A_i|\ge2$ contributes at least $L-1>0$. 
Equality therefore holds precisely when $|\A_i|=|\B_i|=1$ for every $i$. 
Equivalently, each member of $\A$ has exactly one neighbour in $\Sx$ in $H_t$, and these neighbours are distinct.
\end{proof}

We next show that every family with the same size as a star and few edges in $H_{p_-}$ is close to a star. 
By allowing up to $C\lambda^2$ edges, we can apply the result in Section~\ref{sec:proof} after enlarging an independent family.

\begin{theorem}\label{thm:close}
For every fixed $C>0$, with high probability, 
every family $\F\subseteq V(K(n,k))$ with $|\F|=\binom{n-1}{k-1}$ and $e_{H_{p_-}}(\F)\le C\lambda^2$ satisfies
$\operatorname{dist}_{\star}(\F)<\frac1{100}\binom{n-k-1}{k-1}.$
\end{theorem}

\begin{proof}
Throughout this proof, $C$ is the fixed constant in the statement, $H=H_{p_-}$, and $h=C\lambda^2$. We first reduce the problem to families satisfying \eqref{eq:sparse}.

\begin{claim}\label{clm:sparse}
With high probability, every family $\F\subseteq V(K(n,k))$ of size $\binom{n-1}{k-1}$ with $e_H(\F)\le h$ and 
$\sigma=\operatorname{dist}_{\star}(\F)\ge\frac{1}{100}\binom{n-k-1}{k-1}$ satisfies \eqref{eq:sparse}.
\end{claim}

\begin{proof}
Fix a family $\F$ satisfying the size and distance conditions of the claim, 
and suppose that it violates \eqref{eq:sparse}, the stated upper bound on $e_{K(n,k)}(\F)$. 
Let $x=x(\F)$. 
Each member of $\F$ belongs to exactly $k$ stars, so $\sum_{y\in[n]}|\F\cap\mathcal S_y|=k|\F|$. 
Since $x$ maximizes $|\F\cap\Sx|$, we have $|\F\cap\Sx|\ge k|\F|/n$. 
Hence $\sigma=|\F|-|\F\cap\Sx|\le(n-k)|\F|/n$. 
As $\binom{n-1}{k}=\frac{n-k}{k}|\F|$, it follows that $\binom{n-1}{k}/\sigma\ge n/k>2$.

Each edge induced by $\F$ in $K(n,k)$ appears in $H$ independently with probability $p_-=(1-\varepsilon)p_0$. Thus $e_H(\F)$ is binomial with mean
\[
\mu=p_-e_{K(n,k)}(\F)>5(1-\varepsilon)\sigma\log\frac{\binom{n-1}{k}}{\sigma}.
\]
By Lemma \ref{lem:binomial-estimates}, the lower bound on $\sigma$ grows exponentially in $n$. Since $\log(\binom{n-1}{k}/\sigma)\ge\log 2$ and $h=O(n^2)$, we have $h/\mu=o(1)$. In particular, $h(1+\log(\mu/h))=o(\mu)$, since $u(1+\log(1/u))\to0$ as $u\to0$. Lemma \ref{lem:chernoff} therefore yields
\[
\mathbb P\bigl(e_H(\F)\le h\bigr)
\le \exp\bigl(-\mu+h(1+\log(\mu/h))\bigr)
\le \exp\left(-(5(1-\varepsilon)-o(1))\sigma\log\frac{\binom{n-1}{k}}{\sigma}\right).
\]
To sum this probability over the possible families, fix $x$ and $\sigma$. Every such $\F$ is obtained by deleting $\sigma$ members from $\Sx$ and adding $\sigma$ members from outside $\Sx$. Since $\binom{n-1}{k-1}\le\binom{n-1}{k}$, the number of choices is at most
\[
\binom{\binom{n-1}{k-1}}{\sigma}\binom{\binom{n-1}{k}}{\sigma}
\le \left(\frac{e\binom{n-1}{k}}{\sigma}\right)^{2\sigma}
\le \exp\left(\left(2+\frac{2}{\log 2}\right)\sigma\log\frac{\binom{n-1}{k}}{\sigma}\right),
\]
where the last inequality uses $\log(\binom{n-1}{k}/\sigma)\ge\log 2$. 
Since $\varepsilon<1/100$, we have $5(1-\varepsilon)>2+2/\log 2$. 
Thus, for fixed $x$ and $\sigma$, the probability that some family $\F$ with centre $x$ and distance $\sigma$ violates \eqref{eq:sparse} and satisfies $e_H(\F)\le h$ is at most $e^{-c_0\sigma}$ for some fixed $c_0>0$.

Finally, there are at most $n\binom{n-1}{k}$ choices for $(x,\sigma)$. 
Since $\sigma\ge\frac1{100}\binom{n-k-1}{k-1}$, the probability that any counterexample exists is at most
\[
n\binom{n-1}{k}\exp\left(-\frac{c_0}{100}\binom{n-k-1}{k-1}\right)
=\exp\left(\lambda-\frac{c_0}{100}\binom{n-k-1}{k-1}\right)=o(1),
\]
where the last equality follows from $\lambda=O(n)$ and the exponential growth of $\binom{n-k-1}{k-1}$. This proves the claim.
\end{proof}

We record the following estimate for summing the remaining probability bounds over $x$ and $\sigma$.

\begin{claim}\label{clm:sum}
For each $x\in[n]$ and each integer $\sigma$ satisfying $\frac1{100}\binom{n-k-1}{k-1}\le \sigma\le\binom{n-1}{k-1}$,
let $E_{x,\sigma}$ be an event. If there is a fixed constant $c_1>0$ such that $\mathbb P(E_{x,\sigma})\le e^{-c_1\sigma\lambda}$ for every such pair $(x,\sigma)$, then
\[
\mathbb P\left(\bigcup_{x,\sigma}E_{x,\sigma}\right)=o(1).
\]
\end{claim}

\begin{proof}
There are $n$ choices for $x$. Since $\binom{n-1}{k-1}<\binom{n-1}{k}$, the union bound gives
\[
\mathbb P\left(\bigcup_{x,\sigma}E_{x,\sigma}\right)
\le n\sum_{\sigma=\left\lceil\frac1{100}\binom{n-k-1}{k-1}\right\rceil}^{\binom{n-1}{k}} e^{-c_1\sigma\lambda}.
\]
The sum has at most $\binom{n-1}{k}$ terms, each at most $\exp\bigl(-\frac{c_1}{100}\binom{n-k-1}{k-1}\lambda\bigr)$ by the lower bound on $\sigma$. Using $n\binom{n-1}{k}=e^\lambda$, we obtain
\begin{equation}\label{eq:sum}
n\sum_{\sigma=\left\lceil\frac1{100}\binom{n-k-1}{k-1}\right\rceil}^{\binom{n-1}{k}} e^{-c_1\sigma\lambda}
\le \exp\left[-\left(\frac{c_1}{100}\binom{n-k-1}{k-1}-1\right)\lambda\right]
=o(1),
\end{equation}
since $\binom{n-k-1}{k-1}\to\infty$ and $\lambda\to\infty$. This proves the claim.
\end{proof}

By Claim \ref{clm:sparse} and the definition of $\T_x(\sigma)$, it is enough to consider $\F\in\T_x(\sigma)$. Here $x=x(\F)$ is the centre and $\sigma=\operatorname{dist}_{\star}(\F)$.
For each $\F\in\T_x(\sigma)$, let $\A=\F\setminus\Sx$ and $\B=\Sx\setminus\F$. Since $|\F|=|\Sx|$, both $\A$ and $\B$ have size $\sigma$. Define
\[
\A_0=\left\{A\in\A:d_{K(n,k)}(A,\B)<\frac{1}{\sqrt n}\binom{n-k-1}{k-1}\right\}.
\]
Thus $\A\setminus\A_0$ is the subfamily counted in Lemma~\ref{lem:counts}(i). Both $\A_0$ and $\A\setminus\A_0$ are determined by $\F$ in the graph $K(n,k)$. The next claim shows that the first subfamily is small.

\begin{claim}\label{clm:fewlow}
With high probability, for every $x\in[n]$ and every integer $\sigma\ge\frac1{100}\binom{n-k-1}{k-1}$, each $\F\in\T_x(\sigma)$ with $e_H(\F)\le h$ satisfies
\begin{equation}\label{eq:fewlow}
|\A_0|\le \sigma/\log\log n.
\end{equation}
\end{claim}
\begin{proof}
Recall the constant $\eta$ and the random variable $Z$ defined before Lemma~\ref{lem:window}.
A pair $(x,A)$ is counted by $Z$ precisely when $A\notin\Sx$ and $d_H(A,\Sx)<\eta\lambda$, since $H=H_{p_-}$.
On the event $Z\le \binom{n-1}{k}^{\beta/2}$, each centre has at most $\binom{n-1}{k}^{\beta/2}$ vertices with such a degree. 
By Lemma \ref{lem:binomial-estimates} and $\sigma\ge \frac1{100}\binom{n-k-1}{k-1}$, we deduce
\[
\binom{n-1}{k}^{\beta/2}\le\sqrt{\binom{n-k-1}{k-1}}=o(\sigma/\log\log n).
\]
If $e_H(\F)\le h$, at most $h$ members of $\A_0$ have a neighbour in $\Sx\setminus\B$ in $H$, since each contributes a different edge induced by $\F$. 
Moreover, $h=o(\sigma/\log\log n)$. 
Thus, if $|\A_0|>\sigma/\log\log n$, deleting these members and those with fewer than $\eta\lambda$ star neighbours leaves at least $\sigma/(2\log\log n)$ members for sufficiently large $n$. For every remaining member $A\in\A_0$, all its neighbours in $\Sx$ in $H$ belong to $\B$, so $d_H(A,\B)=d_H(A,\Sx)\ge\eta\lambda$.

We now bound the probability that a fixed family has this many such members. Fix $\F\in\T_x(\sigma)$ with $\sigma\ge\frac1{100}\binom{n-k-1}{k-1}$. For $A\in\A_0$, each of the $d_{K(n,k)}(A,\B)$ edges from $A$ to $\B$ in $K(n,k)$ appears in $H$ independently with probability $p_-$. Thus $d_H(A,\B)$ is binomial with mean
\[
\mu_A=p_-d_{K(n,k)}(A,\B)
\le \frac{p_-}{\sqrt n}\binom{n-k-1}{k-1}
=\frac{(1-\varepsilon)\lambda}{\sqrt n}.
\]
If $\mu_A=0$, then $d_H(A,\B)=0$. Otherwise, $\eta\lambda>\mu_A$ for sufficiently large $n$, and Lemma \ref{lem:chernoff} gives
\[
\mathbb P\bigl(d_H(A,\B)\ge\eta\lambda\bigr)
\le \left(\frac{e\mu_A}{\eta\lambda}\right)^{\eta\lambda}
\le \left(\frac{e}{\eta\sqrt n}\right)^{\eta\lambda}
\le \exp\left(-\frac{\eta}{3}\lambda\log n\right),
\]
where the last inequality follows from $\log(\eta\sqrt n/e)\ge\frac13\log n$ for sufficiently large $n$.

Let $r=\lfloor\sigma/(2\log\log n)\rfloor$. 
Since the lower bound on $\sigma$ grows exponentially in $n$, we have $r\ge\sigma/(3\log\log n)$ for sufficiently large $n$. 
Distinct members of $\A_0$ lie outside $\Sx$, whereas $\B\subseteq\Sx$. Their edge sets into $\B$ are therefore disjoint, so the corresponding degrees in $H$ are independent. For any fixed $r$ members, the probability that all have degree at least $\eta\lambda$ into $\B$ is thus at most $\exp(-r\eta\lambda\log n/3)$. Since $|\A_0|\le\sigma$, a union bound over at most $\binom{\sigma}{r}\le 2^\sigma$ choices gives
\[
\mathbb P\left(\left|\{A\in\A_0:d_H(A,\B)\ge\eta\lambda\}\right|\ge r\right)
\le 2^\sigma\exp\left(-\frac{\eta\sigma\lambda\log n}{9\log\log n}\right).
\]

By the first part of the argument, the event $Z\le\binom{n-1}{k}^{\beta/2}$, $e_H(\F)\le h$, and $|\A_0|>\sigma/\log\log n$ requires at least $r$ such members of $\A_0$.

For fixed $x$ and $\sigma$, the counting bound in the proof of Claim~\ref{clm:sparse} gives at most $(e\binom{n-1}{k}/\sigma)^{2\sigma}\le e^{2\sigma\lambda}$ choices for $\F$.
By a union bound, the probability that $Z\le\binom{n-1}{k}^{\beta/2}$ and some $\F\in\T_x(\sigma)$ satisfies both $e_H(\F)\le h$ and $|\A_0|>\sigma/\log\log n$ is at most
\[
e^{2\sigma\lambda}\,2^\sigma
\exp\left(-\frac{\eta\sigma\lambda\log n}{9\log\log n}\right)
\le e^{-2\sigma\lambda}
\]
for sufficiently large $n$, since $\eta>0$ is fixed and $\log n/\log\log n\to\infty$. By \eqref{eq:sum}, summing this bound over all admissible pairs $(x,\sigma)$ gives $o(1)$. Lemma \ref{lem:window} also gives $\mathbb P(Z>\binom{n-1}{k}^{\beta/2})=o(1)$. Hence, with high probability, every family under consideration with $e_H(\F)\le h$ satisfies $|\A_0|\le\sigma/\log\log n$, as claimed.
\end{proof}

By Claim~\ref{clm:fewlow}, we may now restrict attention to $\F\in\T_x(\sigma)$ satisfying \eqref{eq:fewlow}. For fixed $x$ and $\sigma$, this collection of families is determined by $K(n,k)$, so we may estimate probabilities in $H$ for each fixed choice.

\begin{claim}\label{clm:countA}
For fixed $x,\sigma$, the number of distinct families $\A=\F\setminus\Sx$ arising from $\F\in\T_x(\sigma)$ satisfying \eqref{eq:fewlow} is at most $\exp(o(\sigma\lambda))$.
\end{claim}
\begin{proof}
By Lemma \ref{lem:counts}(i), there are at most $\exp(o(\sigma\lambda))$ choices for $\A\setminus\A_0$. On the other hand, \eqref{eq:fewlow} implies that there are at most
\[
\sum_{j=0}^{\lfloor \sigma/\log\log n\rfloor}\binom{\binom{n-1}{k}}{j}\le(\sigma+1)\binom{n-1}{k}^{\sigma/\log\log n}=\exp(o(\sigma\lambda))
\]
choices for $\A_0$. 
Since $\A=(\A\setminus\A_0)\cup\A_0$, the product of the two bounds is an upper bound on the number of distinct $\A$.
\end{proof}
It remains to show that, with high probability, every $\F\in\T_x(\sigma)$ satisfying \eqref{eq:fewlow} and $\sigma\ge\frac1{100}\binom{n-k-1}{k-1}$ has $e_H(\F)>h$. With $\gamma$ as chosen after Theorem~\ref{thm:edges}, we distinguish two cases according to $e_{K(n,k)}(\A)$.

\medskip
\noindent\textbf{Case 1.} $e_{K(n,k)}(\A)\ge\frac{\gamma\sigma}{2}\binom{n-k-1}{k-1}$.

Fix $x$, $\sigma$, and one such $\A$. Each edge induced by $\A$ in $K(n,k)$ appears in $H$ independently with probability $p_-$, so $e_H(\A)$ is binomial with mean
\[
\mu=p_-e_{K(n,k)}(\A)
\ge p_-\frac{\gamma\sigma}{2}\binom{n-k-1}{k-1}
=\frac{(1-\varepsilon)\gamma}{2}\sigma\lambda.
\]
Since $h=C\lambda^2$ and $\sigma\ge\frac1{100}\binom{n-k-1}{k-1}$ grows exponentially in $n$, the ratio $h/\mu$ tends to zero. Thus $h(1+\log(\mu/h))=o(\mu)$. By Lemma~\ref{lem:chernoff} and $(1-\varepsilon)/2>1/3$,
\[
\mathbb P\bigl(e_H(\A)\le h\bigr)
\le \exp\bigl(-\mu+h(1+\log(\mu/h))\bigr)
\le e^{-\gamma\sigma\lambda/3}.
\]
For fixed $x$ and $\sigma$, Claim \ref{clm:countA} bounds the number of possible $\A$ by $\exp(o(\sigma\lambda))$. A union bound therefore shows that the probability that any such $\A$ satisfies $e_H(\A)\le h$ is at most
\[
\exp\bigl(-\gamma\sigma\lambda/3+o(\sigma\lambda)\bigr)
\le e^{-\gamma\sigma\lambda/4}
\]
for sufficiently large $n$. Summing over $x$ and $\sigma$ by \eqref{eq:sum}, with $c_1=\gamma/4$, gives a total probability of $o(1)$. Hence, with high probability, every family under consideration in Case 1 satisfies $e_H(\F)\ge e_H(\A)>h$.

\medskip
\noindent\textbf{Case 2.} $e_{K(n,k)}(\A)<\frac{\gamma\sigma}{2}\binom{n-k-1}{k-1}$.
By Theorem~\ref{thm:edges} and the choice of $\gamma$, the family $\F$ induces at least $\gamma\sigma\binom{n-k-1}{k-1}$ edges in $K(n,k)$. Since the part of $\F$ inside the star is independent, subtracting the edges inside $\A$ yields
\begin{equation}\label{eq:hostcut}
e_{K(n,k)}(\A,\Sx\setminus\B)
=e_{K(n,k)}(\F)-e_{K(n,k)}(\A)
\ge\frac{\gamma\sigma}{2}\binom{n-k-1}{k-1}.
\end{equation} 

For the rest of Case~2, fix $0<\zeta\le1/2$ such that $16e\zeta/(\gamma\xi)\le e^{-160/\gamma}$. For each family $\F$ under consideration, define
\[
\B_1=\{B\in\B:d_{K(n,k)}(B,\A)\ge\zeta D\},
\quad \text{and} \quad
\B_0=\B\setminus\B_1.
\]
Since $\Sx\setminus\B_1$ is the disjoint union of $\Sx\setminus\B$ and $\B_0$,
\[
e_H(\A,\Sx\setminus\B)
=e_H(\A,\Sx\setminus\B_1)-e_H(\A,\B_0).
\]
It therefore suffices to obtain a lower bound for the first term and an upper bound for the second. We prove both estimates in the following claim.

\begin{claim}\label{clm:two-counts}
With high probability, for every $x\in[n]$ and every integer $\sigma\ge\frac1{100}\binom{n-k-1}{k-1}$, each $\F\in\T_x(\sigma)$ in Case~2 satisfying \eqref{eq:fewlow} satisfies both
\begin{equation}\label{eq:randomlower}
e_H(\A,\Sx\setminus\B_1)\ge\gamma\sigma\lambda/8
\end{equation}
and
\begin{equation}\label{eq:randomupper}
e_H(\A,\B_0)<\gamma\sigma\lambda/16.
\end{equation}
\end{claim}

\begin{proof}
Fix $x$ and $\sigma$. Claim~\ref{clm:countA} bounds the number of choices for $\A$, and Lemma~\ref{lem:counts}(ii), with the fixed $\zeta$ from Case~2, bounds the number of choices for $\B_1$. Hence there are at most $\exp(o(\sigma\lambda))$ possible pairs $(\A,\B_1)$. For any resulting pair $(\A,\B_1)$ in Case~2, choose a family $\F$ from which it arises. Since $\B_1\subseteq\B$, the edges counted in \eqref{eq:hostcut} also join $\A$ to $\Sx\setminus\B_1$. For this fixed pair, $e_H(\A,\Sx\setminus\B_1)$ is binomial with mean
\[
\mu=p_-e_{K(n,k)}(\A,\Sx\setminus\B_1)
\ge (1-\varepsilon)\gamma\sigma\lambda/2
\ge\gamma\sigma\lambda/3.
\]
Since $\gamma\sigma\lambda/8<\mu/2$, Lemma~\ref{lem:chernoff} bounds the probability of violating \eqref{eq:randomlower} by $e^{-\mu/8}\le e^{-\gamma\sigma\lambda/24}$. A union bound over the pairs $(\A,\B_1)$, followed by \eqref{eq:sum}, shows that, with high probability, \eqref{eq:randomlower} holds for every family in the claim.

We next prove \eqref{eq:randomupper}. Fix a possible pair $(\A,\B_0)$. Each member of $\B_0$ has fewer than $\zeta D$ neighbours in $\A$ in $K(n,k)$, and $|\B_0|\le\sigma$. Thus $e_H(\A,\B_0)$ is binomial with mean at most $p_-\zeta D\sigma\le(\zeta/\xi)\sigma\lambda$. If the mean is zero, the upper tail probability is zero. Otherwise, Lemma~\ref{lem:chernoff} and the choice of $\zeta$ give
\[
\Prob\bigl(e_H(\A,\B_0)\ge\gamma\sigma\lambda/16\bigr)
\le\left(\frac{16e\zeta}{\gamma\xi}\right)^{\gamma\sigma\lambda/16}
\le e^{-10\sigma\lambda}.
\]
Each family $\F$ determines its pair $(\A,\B_0)$. By the counting bound in the proof of Claim~\ref{clm:sparse}, there are at most $e^{2\sigma\lambda}$ such families for fixed $x,\sigma$. Hence the probability that any of them violates \eqref{eq:randomupper} is at most $e^{-8\sigma\lambda}$. Summing over $x,\sigma$ by \eqref{eq:sum} proves \eqref{eq:randomupper}.
\end{proof}
By Claim~\ref{clm:two-counts}, with high probability every family under consideration in Case~2 satisfies
\[
e_H(\F)\ge e_H(\A,\Sx\setminus\B)
=e_H(\A,\Sx\setminus\B_1)-e_H(\A,\B_0)
>\frac{\gamma\sigma\lambda}{16}>h,
\]
where the last inequality holds for sufficiently large $n$ because $h=C\lambda^2$ and $\sigma$ grows exponentially in $n$. 

The two cases cover every family under consideration and therefore complete the proof of Theorem~\ref{thm:close}.
\end{proof}

\section{Proofs of the main results}\label{sec:proof}
We use the coupling $H_{q_\ell}=G_{\tau_\ell}$ from Section~\ref{sec:process} to pass from the estimates for $H_t$ to the hitting times of the edge process. In the proofs under \eqref{eq:range} we keep $\xi$, $\varepsilon$, and $\kappa$ fixed as above and use the corresponding $p_-,p_+$, and $L$.

\begin{proof}[\textbf{Proof of Theorem \ref{thm:central}}]
By Lemmas~\ref{lem:window} and \ref{lem:expansion} and Theorem~\ref{thm:close} with $C=1$, the event on which all three conclusions hold has probability $1-o(1)$. We work on this event. Then $p_-<q_1\le q_2\le p_+$. Thus the expansion bound holds at both $q_1$ and $q_2$, and every family independent at either time is also independent in $H_{p_-}$.

\begin{claim}\label{clm:alpha}
The graph $H_{q_1}$ has independence number $\binom{n-1}{k-1}$.
\end{claim}

\begin{proof}
Every star is independent in $H_{q_1}$, so $\alpha(H_{q_1})\ge\binom{n-1}{k-1}$. Suppose that the inequality is strict, and choose an independent family $\F$ of size $\binom{n-1}{k-1}+1$. Delete one member of $\F$ to obtain a family $\F'$ of size $\binom{n-1}{k-1}$. Since $H_{p_-}\subseteq H_{q_1}$, the family $\F'$ is independent in $H_{p_-}$. By Theorem \ref{thm:close}, the centre $x=x(\F')$ satisfies $|\F'\setminus\Sx|<\frac1{100}\binom{n-k-1}{k-1}$.

Using this centre of $\F'$, let $\A=\F\setminus\Sx$ and $\B=\Sx\setminus\F$. Since $|\F|=|\Sx|+1$, subtracting $|\F\cap\Sx|$ from both sizes gives $|\A|=|\B|+1$. Moreover, $\F$ has only one member outside $\F'$, so for sufficiently large $n$,
\[
1\le|\A|\le|\F'\setminus\Sx|+1
<\frac1{100}\binom{n-k-1}{k-1}+1
<\frac1{10}\binom{n-k-1}{k-1}.
\]

By the definition of $q_1$, every member of $\A$ has a neighbour in $\Sx$ in $H_{q_1}$. Since $q_1\in[p_-,p_+]$, Lemma \ref{lem:expansion} with $\ell=1$ gives $|N_{H_{q_1}}(\A)\cap\Sx|\ge|\A|$. On the other hand, independence of $\F$ implies that none of these neighbours belongs to $\F\cap\Sx$. Thus they all lie in $\B$, which has only $|\A|-1$ members. This contradiction proves the claim.
\end{proof}

Since $H_{q_1}=G_{\tau_{\mathrm{super}}}$, Claim \ref{clm:alpha} shows that the independence number has reached $\binom{n-1}{k-1}$ by step $\tau_{\mathrm{super}}$. Thus $\tau_\alpha\le\tau_{\mathrm{super}}$, and the reverse inequality in \eqref{eq:time-order} yields $\tau_\alpha=\tau_{\mathrm{super}}$.

\begin{claim}\label{clm:EKR}
The graph $H_{q_2}$ is EKR.
\end{claim}
\begin{proof}
Since $H_{q_1}\subseteq H_{q_2}$, every independent family in $H_{q_2}$ is also independent in $H_{q_1}$. Claim \ref{clm:alpha} therefore gives $\alpha(H_{q_2})\le\binom{n-1}{k-1}$. Every star remains independent in $H_{q_2}$, so equality holds.
Suppose that a maximum independent family $\F$ in $H_{q_2}$ is not a star. Choose its centre $x=x(\F)$, and let $\A=\F\setminus\Sx$ and $\B=\Sx\setminus\F$. Since $|\F|=|\Sx|$ and $\F\ne\Sx$, we have $|\A|=|\B|\ge1$. Moreover, $\F$ is independent in $H_{p_-}$ because $p_-\le q_2$. Theorem \ref{thm:close} and the choice of $x$ imply that $|\A|=\operatorname{dist}_{\star}(\F)<\frac1{100}\binom{n-k-1}{k-1}$.

By the definition of $q_2$, every member of $\A$ has at least two neighbours in $\Sx$ in $H_{q_2}$. Since $q_2\in[p_-,p_+]$ and $2\le L$, Lemma \ref{lem:expansion} with $\ell=2$ gives $|N_{H_{q_2}}(\A)\cap\Sx|\ge|\A|+1$. Independence of $\F$ forces all these neighbours to lie in $\Sx\setminus\F=\B$, so
\[
|\A|+1\le |N_{H_{q_2}}(\A)\cap\Sx|\le|\B|=|\A|.
\]
This contradiction proves that every maximum independent family in $H_{q_2}$ is a star, as required.
\end{proof}

Since $H_{q_2}=G_{\tau_{\mathrm{near}}}$, Claim \ref{clm:EKR} shows that $G_{\tau_{\mathrm{near}}}$ is EKR. By the definition of $\tau_{\EKR}$, we have $\tau_{\EKR}\le\tau_{\mathrm{near}}$. The reverse inequality in \eqref{eq:time-order} therefore yields $\tau_{\EKR}=\tau_{\mathrm{near}}$.
\end{proof}

\medskip

\begin{proof}[\textbf{Proof of Corollary \ref{cor:all}}]
For each admissible pair $(n,k)$, let $f(n,k)$ denote the probability that at least one of the equalities $\tau_\alpha=\tau_{\mathrm{super}}$ and $\tau_{\EKR}=\tau_{\mathrm{near}}$ fails. We must show that $f(n,k)\to0$ along every admissible sequence with $n\to\infty$.

Suppose to the contrary that this fails. Then, along some admissible sequence, there is a fixed $\varepsilon_0>0$ for which $f(n,k)\ge\varepsilon_0$ at infinitely many terms. These terms form a sequence $(n_j,k_j)$ satisfying $n_j\to\infty$, $2\le k_j<(n_j-1)/2$, and
\[
f(n_j,k_j)\ge\varepsilon_0
\quad\text{for every }j.
\]
The ratios $k_j/n_j$ lie in $[0,1/2]$, so some subsequence converges to a limit $\rho\in[0,1/2]$. The lower bound $f(n_j,k_j)\ge\varepsilon_0$ still holds along this subsequence. We distinguish three cases according to the value of the limit.

\smallskip\noindent\textit{Case 1.} If $\rho=0$, then $k_j=o(n_j)$, so Proposition \ref{prop:boundary} implies $f(n_j,k_j)\to0$.

\smallskip\noindent\textit{Case 2.} If $\rho=1/2$, then $(n_j-2k_j)/n_j=1-2k_j/n_j\to0$. Hence $n_j-2k_j=o(n_j)$, and Proposition \ref{prop:boundary} again implies $f(n_j,k_j)\to0$.

\smallskip\noindent\textit{Case 3.} If $0<\rho<1/2$, choose a fixed $0<\xi<\min\{\rho,1/2-\rho\}$. 
This choice ensures that $\xi<1/4$ and $\xi<\rho<1/2-\xi$. Since the ratios converge, for all sufficiently large $j$,
$\xi n_j\le k_j\le(1/2-\xi)n_j$.
Theorem \ref{thm:central} therefore implies $f(n_j,k_j)\to0$ along this subsequence.

In each case, we obtain $f(n_j,k_j)\to0$. In particular, $f(n_j,k_j)<\varepsilon_0/2$ for sufficiently large $j$, contradicting the lower bound $f(n_j,k_j)\ge\varepsilon_0$. This proves the corollary.
\end{proof}

\medskip

To prove Theorem \ref{thm:linear-levels}, we need extend Theorem \ref{thm:close} to independent families whose size is at most $L$ below that of a star.

\begin{lemma}\label{lem:close-deficit}
With high probability, every independent family $\F$ in $H_{p_-}$ satisfying
\[
\binom{n-1}{k-1}-L\le|\F|\le\binom{n-1}{k-1}
\]
has $\operatorname{dist}_{\star}(\F)<\frac1{100}\binom{n-k-1}{k-1}$.
\end{lemma}

\begin{proof}
We first bound the maximum degree of $H_{p_-}$. 
Each vertex $A$ has $D=\binom{n-k}{k}$ incident edges in $K(n,k)$, each of which appears in $H_{p_-}$ independently with probability $p_-$.
Thus its degree in $H_{p_-}$ has distribution $\operatorname{Bin}(D,p_-)$ with mean $Dp_-\le\lambda/\xi$. Choose a fixed $C_2>e/\xi$ such that $C_2\log(C_2\xi/e)>2$. By Lemma \ref{lem:chernoff},
\[
\Prob\bigl(d_{H_{p_-}}(A,V(K(n,k)))\ge C_2\lambda\bigr)
\le\left(\frac{e}{C_2\xi}\right)^{C_2\lambda}<e^{-2\lambda}.
\]
Since $\binom nk<2\binom{n-1}{k}$ and $n\binom{n-1}{k}=e^\lambda$, a union bound over all vertices gives $\Prob(\Delta(H_{p_-})\ge C_2\lambda)\le 2e^{-\lambda}/n=o(1)$.

By Theorem \ref{thm:close} with $C=\kappa C_2$, its conclusion and the preceding degree bound hold together with high probability. On this event, consider any independent family $\F$ in the stated size range. Add $\binom{n-1}{k-1}-|\F|\le L$ members to obtain a family $\F^+$ with the same size as a star. Since $\F$ is independent in $H_{p_-}$, every edge induced by $\F^+$ has at least one endpoint among the added members. Summing their degrees and using $L\le\kappa\lambda$, we obtain
\[
e_{H_{p_-}}(\F^+)\le L\Delta(H_{p_-})\le\kappa C_2\lambda^2.
\]
Theorem \ref{thm:close} therefore provides a centre $x$ such that $|\F^+\setminus\Sx|<\frac1{100}\binom{n-k-1}{k-1}$. Since $\F$ is contained in the enlarged family, the same star also satisfies
\[
\operatorname{dist}_{\star}(\F)
\le|\F\setminus\Sx|
\le|\F^+\setminus\Sx|
<\frac1{100}\binom{n-k-1}{k-1},
\]
as desired.
\end{proof}

\begin{proof}[\textbf{Proof of Theorem \ref{thm:linear-levels}}]
We first prove the upper bound for all $1\le\ell\le L$. 
With probability $1-o(1)$, Lemmas~\ref{lem:window}, \ref{lem:expansion}, and \ref{lem:close-deficit} hold and $\alpha(H_{q_1})=\binom{n-1}{k-1}$ by Claim~\ref{clm:alpha}. Work on this event. Lemma~\ref{lem:window} gives $p_-<q_1\le\cdots\le q_L\le p_+$.
Thus $H_{q_1}\subseteq H_{q_\ell}$ for every $\ell\le L$, 
so $\alpha(H_{q_\ell})\le\alpha(H_{q_1})=\binom{n-1}{k-1}$. 

Thus the upper bound holds for $\ell=1$.
For the remaining levels, fix $2\le\ell\le L$. 
Suppose that $\F$ is an independent family in $H_{q_\ell}$ that is not contained in any star and has size at least $\binom{n-1}{k-1}-\ell+2$. 
Since $\ell\le L$, we obtain
\[
\binom{n-1}{k-1}-L\le \binom{n-1}{k-1}-\ell+2\le|\F|\le\binom{n-1}{k-1}.
\]
Moreover, $H_{p_-}\subseteq H_{q_\ell}$, so $\F$ is also independent in $H_{p_-}$. Choose $x=x(\F)$ and let $\A=\F\setminus\Sx$. By Lemma \ref{lem:close-deficit}, $|\A|=\operatorname{dist}_{\star}(\F)<\frac1{100}\binom{n-k-1}{k-1}$. Since $\F$ is not contained in $\Sx$, we have $|\A|\ge1$.
Let $\B=\Sx\setminus\F$. By the definition of $q_\ell$, every member of $\A$ has at least $\ell$ neighbours in $\Sx$ in $H_{q_\ell}$. Since $q_\ell\in[p_-,p_+]$ and $1\le|\A|<\frac1{10}\binom{n-k-1}{k-1}$, Lemma \ref{lem:expansion} implies that these vertices have at least $|\A|+\ell-1$ distinct neighbours in $\Sx$. Every such neighbour lies in $\B$, since it is adjacent in $H_{q_\ell}$ to a member of the independent family $\F$. Hence $|\B|\ge|\A|+\ell-1$, and consequently
\[
|\F|=|\Sx|-|\B|+|\A|
\le\binom{n-1}{k-1}-\ell+1,
\]
contrary to the assumed size of $\F$. 
Since the argument applies to every level on the same event, the upper bound holds simultaneously for every $1\le\ell\le L$.

The lower bound holds for every ordering of the edges. To see this, fix any ordering of the edges of $K(n,k)$ and any integer $1\le\ell\le\binom{n-k-1}{k-1}$. By the definition of $\tau_\ell$, there are $x\in[n]$ and $A\notin\Sx$ such that $A$ has fewer than $\ell$ neighbours in $\Sx$ in $G_{\tau_\ell-1}$. At step $\tau_\ell$, the same vertex has at least $\ell$ neighbours in $\Sx$. Since only one edge is added at this step,
\[
\ell\le d_{G_{\tau_\ell}}(A,\Sx)
\le d_{G_{\tau_\ell-1}}(A,\Sx)+1\le\ell.
\]
Thus $A$ has exactly $\ell$ neighbours in $\Sx$ in $G_{\tau_\ell}$.
Delete these $\ell$ neighbours from $\Sx$ and add $A$ to obtain
\[
\F=\{A\}\cup\bigl(\Sx\setminus N_{G_{\tau_\ell}}(A)\bigr).
\]
The remaining members of $\Sx$ all contain $x$, so they are pairwise nonadjacent in $K(n,k)$. By construction, none is adjacent to $A$ in $G_{\tau_\ell}$. Hence $\F$ is independent in $G_{\tau_\ell}$ and has size $\binom{n-1}{k-1}-\ell+1$.
It remains to check that this family is not contained in a star. If $\F$ were contained in a star with centre $y$, then $y\in A$ since $A\in\F$. However, $B=(A\setminus\{y\})\cup\{x\}$ belongs to $\Sx$ and meets $A$ in $k-1\ge1$ elements. Thus $B$ is not a neighbour of $A$ in $K(n,k)$ and belongs to $\F$. Since $y\notin B$, this is a contradiction.

Combining the upper and lower bounds, we conclude that, with high probability, for every integer $1\le\ell\le L$, the largest independent family in $G_{\tau_\ell}$ not contained in any star has size $\binom{n-1}{k-1}-\ell+1$.
Finally, we relate the range of levels to the statement of the theorem. Since $\xi n\le k\le(1/2-\xi)n$, we have 
\[
\lambda=\log\bigl(n\binom{n-1}{k}\bigr)\ge\log\binom{n-1}{k}\ge k\log\frac{n-1}{k}\ge\xi n\log 2.
\]
Choose $c_\xi=\kappa\xi\log 2/2$. 
Then $L=\lfloor\kappa\lambda\rfloor\ge 2c_\xi n-1\ge c_\xi n$ for sufficiently large $n$. 
This completes the proof.
\end{proof}

\section*{Acknowledgements}
\noindent This research is supported by the National Key R\&D Program of China under grant number 2024YFA1013900, 
the NSFC under grant number 12471327, 
and the China Postdoctoral Science Foundation under Grant Number 2026M793375.

\section*{Declaration on the use of AI}
The author(s) used ChatGPT (GPT-5.6) to assist in discussing proof strategies, checking proofs, improving exposition, and exploring possible approaches to Question~\ref{ques:nonstar}.
All mathematical arguments and conclusions included in the manuscript were carefully reviewed and independently verified by the author(s), who take full responsibility for the content of the work.

\end{document}